\documentclass[11pt,a4paper]{article}
\usepackage[T1]{fontenc}
\usepackage{lmodern,amsmath,amssymb,amsthm,booktabs,array}
\usepackage[margin=1in]{geometry}
\usepackage[colorlinks=true,allcolors=blue]{hyperref}
\usepackage{xurl}
\hypersetup{pdftitle={Binary trees minimising Matula numbers},pdfauthor={Audace A. V. Dossou-Olory, Haobo Ma, Wenlin Zhang},pdfsubject={Extremal rooted binary trees}}

\newtheorem{theorem}{Theorem}
\newtheorem{lemma}[theorem]{Lemma}

\theoremstyle{definition}

\theoremstyle{remark}

\title{Binary trees minimising Matula numbers}
\author{Audace A. V. Dossou-Olory$^{1}$ \quad Haobo Ma$^{2}$ \quad Wenlin Zhang$^{2,3}$\\[4pt]
\small $^{1}$University of Abomey-Calavi, Benin\\
\small $^{2}$ChronoAI Pte Ltd, Singapore\\
\small $^{3}$National University of Singapore, Singapore}
\date{24 December 2026}
\begin{document}
\maketitle

\begin{abstract}
Which rooted binary tree with a prescribed number of leaves has the
smallest Matula number? We prove that the tree proposed by Dossou-Olory
is the unique minimiser up to rooted isomorphism. Starting with the
largest perfect binary tree having at most the prescribed number of leaves,
give successive leaves from the left two new children each until the
required size is reached. We determine the two branch sizes at the root
by regrouping three or four subtrees and optimising the new branches. The key to comparing four subtrees
is that, if $m_n$ is the minimum for $n$ leaves and $p_j$ is the $j$th
prime, the successive slopes of $\log p_{m_n}$ against $\log m_n$
decrease strictly from $n=2$ onwards.
\end{abstract}

\section{The minimum and the tree attaining it}

Dossou-Olory (the first author) asked in \cite[Section~4, p.~223]{D} how to
\lq\lq characterise the tree that minimises the Matula number over all binary
trees (rooted trees in which every vertex has outdegree exactly 0 or 2)
with a given number of leaves\rq\rq. He proposed a tree $S_n$ and reported
numerical evidence for the minimum through $18$ leaves. We prove that
$S_n$ is the unique minimiser for every $n$, up to rooted isomorphism.

Write $p_j$ for the $j$th prime, with $p_1=2$. Matula's encoding
\cite{D,M} assigns the one-vertex tree the number $1$. If the branches
at the root of $T$ are $T_1,\ldots,T_d$, then
\[
 M(T)=\prod_{i=1}^d p_{M(T_i)}.
\]
A branch consists of a child and all its descendants, rooted at that child.
Children are unordered and leaves are unlabelled.

Prime factorisation recovers the multiset of branch numbers from $M(T)$
and hence, recursively, the whole tree \cite[p.~216]{D}. One can therefore
read structural information from an integer. For instance, Deutsch
\cite[preprint, Proposition~3.5, p.~4]{De} gives a recursion for the number of leaves
in a nontrivial tree. Here we reverse the question and seek the smallest
integer encoding a binary tree with a given leaf count. Allowing arbitrary
outdegrees other than one changes the answer. The star then minimises
$M$ for $n\ge2$ leaves \cite[Theorem~1, p.~220]{D}, and it ceases to be
binary as soon as $n>2$.

In a perfect binary tree all leaves are at the same depth. For the
construction below, temporarily order the two children of each internal
vertex. All such orders on a perfect tree give the same ordered shape,
so forgetting the order after the construction gives a well-defined
rooted tree.

\newpage
\begin{theorem}\label{main}
Let $n\ge1$ be an integer and let $D$ be the largest power of two at most
$n$. Form $S_n$ from a perfect rooted binary tree with $D$ leaves by giving
each of its first $n-D$ leaves two new children, in left-to-right order.
For every rooted tree $T$ with $n$ leaves in which each vertex has zero or
two children, its Matula number $M(T)$ satisfies
\[
 M(T)\ge M(S_n),
\]
with equality exactly when $T$ is isomorphic to $S_n$ as a rooted tree.
\end{theorem}

For $n\ge2$ write $D=2K$. The two halves of the initial tree each have
$K$ leaves. Up to $K$ expansions take place in one half and any further
expansions occur in the other. Thus the branches are themselves trees of
the same form, with sizes in increasing order given by
\begin{equation}\label{split}
 (K,n-K) \quad(2K\le n\le3K),\qquad
 (n-2K,2K) \quad(3K<n<4K).
\end{equation}
These are the splits defining $S_n$ in \cite[p.~223]{D}. Starting with
$\ell_1=1$, the same paper defines $\ell_n=p_{\ell_i}p_{\ell_j}$ for
the split $(i,j)$ in \eqref{split}. Thus $\ell_n=M(S_n)$.
The construction in Theorem~\ref{main} also gives the almost complete
tree $F(n)$ of Alochukwu et al.\ \cite[Definition~14, p.~12]{A},
who trace the rooted construction to Sz\'ekely and Wang \cite{SW}.
It is also the greedy-from-the-bottom (GFB) tree. Indeed, its root
splits \eqref{split} are those of the GFB tree, and the same holds
recursively for both branches \cite[preprint, Lemma~5 and Proposition~5,
p.~33]{Cor}.

\section{How to compare two splits}

Write $m_n$ for the least Matula number among binary trees with $n$
leaves. Theorem~\ref{main} asserts in particular that $m_n=\ell_n$.
We put $q_n=p_{m_n}$. This differs from the notation in
\cite[Theorem~5, p.~222]{D}, where $q_n$ is the Matula number of
the binary caterpillar $F_n$.
Ryde's entry \cite{O} cites \cite{D} and records the recurrence
\begin{equation}\label{rec}
 m_1=1,\qquad m_n=\min_{i+j=n,\ i,j\ge1} q_iq_j\quad(n\ge2).
\end{equation}
Indeed, for fixed branch sizes each branch must minimise separately, since
$p_j$ increases strictly with $j$. Conversely, joining two minimising
branches realises the corresponding product.

The entry lists the minima through $23$ leaves, with terms $16$ to $23$
contributed by M.~S. Branicky in August 2026.

Call a split $i+j=n$ optimal if it attains the minimum in \eqref{rec}.
A fringe subtree consists of a vertex and all its descendants.
In a minimising tree every fringe subtree is optimal for its own leaf
count, since any strict improvement would propagate up to the root.
For a comparison of three subtrees we take one branch at the root and
the two branches of the other. For a comparison of four we take the two
branches of each root branch. We specify these subtrees by their leaf
counts and always use optimal trees for the indicated counts.

At six leaves the split $2+4$ costs $7\cdot227=1589$, whereas $3+3$
costs $43^2=1849$. Both trees have two leaves at depth two and four at
depth three. Thus the leaf depths alone do not determine which tree is
better. The improvement comes from regrouping four subtrees of sizes
$1,2,1,2$ into the pairs $(1,1)$ and $(2,2)$. In fact
$m_2m_4=m_3^2$ but $q_2q_4<q_3^2$.

The following two properties let us use such regroupings in general.
We prove them in Section~\ref{est}. All logarithms are natural.

\begin{lemma}\label{num}
Let $m_n$ be the least Matula number among rooted trees with $n$ leaves
in which every vertex has zero or two children. Let $p_j$ be the $j$th
prime, $q_n=p_{m_n}$ and $r_n=q_n/m_n$. For $n\ge2$, both $m_n$ and
$r_n$ increase strictly with $n$, and the slopes
\[
 L_n=\frac{\log q_{n+1}-\log q_n}{\log m_{n+1}-\log m_n}
\]
decrease strictly with $n$.
\end{lemma}

For three subtrees, suppose the root has branches of sizes $a$ and
$c+d$, where $c+d$ is split optimally into $c,d$. If $a<d$, we can
lower the Matula number by bringing the subtree of size $d$ up to
the root and pairing it with an optimal tree of size $a+c$.
Indeed, $m_{a+c}\le q_aq_c$, and $2\le a+c<c+d$ gives
$r_{a+c}<r_{c+d}$ by Lemma~\ref{num}. Hence
\begin{equation}\label{three}
 q_{a+c}q_d\le r_{a+c}q_aq_cq_d<r_{c+d}q_aq_cq_d=q_aq_{c+d}.
\end{equation}

For four subtrees we use the following implication. If
$2\le a'<a\le b<b'$ and $m_{a'}m_{b'}\le m_a m_b$, then
\begin{equation}\label{four}
 q_{a'}q_{b'}<q_aq_b.
\end{equation}
Indeed, taking logarithms of $m_{a'}m_{b'}\le m_a m_b$ gives
\[
 \log m_a-\log m_{a'}\ge\log m_{b'}-\log m_b>0.
\]
On each interval the secant slope of $\log q$ against $\log m$ is a
weighted average of the $L_i$, with weights proportional to the positive
increments of $\log m$. Since $L_i$ decreases strictly by
Lemma~\ref{num}, every slope on the first interval exceeds every slope
on the second, even when $a=b$. Multiplying the positive average slopes
by the respective increments above gives
$\log q_a-\log q_{a'}>\log q_{b'}-\log q_b$.
Exponentiating gives \eqref{four}.

The GFB tree also minimises sums of strictly increasing, strictly
concave functions of the leaf counts below internal vertices
\cite[preprint, Theorem~4.1, p.~6]{CFS}. The natural additive cost in
our recurrence is $\log r_n$, since
\[
 \log q_n=\log r_n+\min_{i+j=n,\ i,j\ge1}(\log q_i+\log q_j)
 \qquad(n\ge2).
\]
The values in Section~\ref{est} give $r_8^2<r_7r_9$, so $\log r_n$
fails the midpoint inequality for concavity in $n$. The change of
variable to $\log m_n$ in Lemma~\ref{num} is what makes \eqref{four}
possible.

\section{Forcing the root split}

\begin{proof}[Proof of Theorem~\ref{main} assuming Lemma~\ref{num}]
Alochukwu et al.\ use subtree switches to compare the security of trees
\cite[Section~2.2, Lemma~6, p.~5]{A}. Here we compare prime products at the root. We prove by strong induction on $n$
that every optimal split is \eqref{split}. The one-leaf tree is unique,
and the only split of two leaves is $1+1$.

Let $n>2$ and take an optimal split $a\le b$. In this proof choose the
power of two $K$ by $K\le a<2K$. We shall recover $2K\le n<4K$ from
optimality.

\smallskip\noindent\textit{First, $b\le2K$.}
Suppose instead that $b>2K$, and split $b=c+d$ optimally with $c\le d$.
If $d>a$, \eqref{three} lowers the cost, which is impossible. Hence
$d\le a<2K$, so $2K<b<4K$. Applied to $b$, the induction hypothesis
excludes $d=2K$ and forces $c=K$ and $d>K$.

Now $2K<a+d<4K$ and $a+d=n-K<n$. Take an optimal split
$a+d=u+v$ with $u\le v$. By induction either $u=K<d$ or
$v=2K$ and $u=a+d-2K<d$. In both cases $K+u<K+d=b$.
Use \eqref{rec} first at $K+u$ and then at $a+d$ to obtain
\[
 \begin{aligned}
 q_{K+u}q_v
 &\le r_{K+u}q_Kq_uq_v\\
 &\le r_{K+u}q_Kq_aq_d
 <r_bq_Kq_aq_d=q_aq_b.
 \end{aligned}
\]
The new sizes still sum to $n$, contradicting minimality.

\smallskip\noindent\textit{Next, $a=K$ or $b=2K$.}
Otherwise $K<a\le b<2K$, which requires $K\ge2$.
Split $a=A+s$ and $b=t+B$ optimally with $A\le s$ and $t\le B$.
Induction with the power $K/2$ places all four parts in $[K/2,K]$.
Moreover $s>K/2$ and $t<K$. Thus $K<s+t<2K$ and $s+t=n-A-B<n$.
Take an optimal split $s+t=u+v$ with $u\le v$. By induction either
$u=K/2<s$ or $v=K>t$. In either case $s-u=v-t>0$ since $s+t=u+v$.

Set $a'=A+u$ and $b'=B+v$. We have $K\le a'<a\le b<b'$,
$a'+b'=n$, and
\[
 m_{a'}m_{b'}\le q_Aq_uq_vq_B
 =q_A m_{s+t}q_B\le q_Aq_sq_tq_B=m_am_b.
\]
Equation \eqref{four} now gives the desired contradiction.
For example, at $5+7$ the two splits are $2+3$ and $3+4$.
Replacing the middle $3+3$ by $2+4$ gives the better split $4+8$.

Finally $K\le a\le b\le2K$ and $a<2K$ imply $2K\le n<4K$.
The two endpoint possibilities give exactly \eqref{split}, agreeing
at $n=3K$. Both branches must minimise at their own sizes by \eqref{rec}.
Applying the same conclusion recursively determines the entire rooted
tree, up to interchanging children.
\end{proof}

\section{Prime estimates along the minima}\label{est}

Both $m_n$ and $q_n$ are strictly increasing. Indeed, $m_2=4>m_1$.
For $n\ge3$ take an optimal split $i+j=n$ with $i\le j$. Then
$2\le j<n$, so induction gives $q_j>q_{j-1}$ and hence
$m_n=q_iq_j>q_iq_{j-1}\ge m_{n-1}$. Strict increase of the primes
now gives $q_n>q_{n-1}$.

Put $x_n=\log q_n$ and $y_n=\log r_n$. Since $m_n$ and $q_n$
are strictly increasing, for $n\ge3$ we have
\[
 w_n=\frac{y_n-y_{n-1}}{x_n-x_{n-1}}
     =1-\frac{\log(m_n/m_{n-1})}{\log(q_n/q_{n-1})}<1.
\]
We prove that $w_n$ is positive and strictly decreasing for $n\ge3$.
Positivity gives $r_n>r_{n-1}$, and strict decrease carries over to
$L_{n-1}=1/(1-w_n)$. This proves both assertions of Lemma~\ref{num}
once the bounds on $w_n$ are established.

\subsection{The first twelve values}

Applying \eqref{rec} to every unordered split gives the following
table. The first eleven entries in the $m_n$ column agree with those of
$\ell_n$ in \cite[p.~223]{D}. The last column gives open intervals
with rational endpoints.

\begin{center}
\begin{tabular}{rrrrl}
\toprule
$n$ & split & $m_n$ & $q_n$ & $w_n$\\
\midrule
1 & & 1 & 2 & \\
2 & $1+1$ & 4 & 7 & \\
3 & $1+2$ & 14 & 43 & $(.30,.32)$\\
4 & $2+2$ & 49 & 227 & $(.24,.26)$\\
5 & $2+3$ & 301 & 1993 & $(.16,.17)$\\
6 & $2+4$ & 1589 & 13399 & $(.12,.14)$\\
7 & $3+4$ & 9761 & 101939 & $(.10,.11)$\\
8 & $4+4$ & 51529 & 632483 & $(.08,.095)$\\
9 & $4+5$ & 452411 & 6619099 & $(.070,.078)$\\
10 & $4+6$ & 3041573 & 50717791 & $(.060,.069)$\\
11 & $4+7$ & 23140153 & 435812491 & $(.053,.059)$\\
12 & $4+8$ & 143573641 & 2980878343 & $(.050,.052)$\\
\bottomrule
\end{tabular}
\end{center}

Here are details for reproducing the finite calculation. Test each
listed $Q=q_n$ for primality by trial division through $\lfloor\sqrt Q\rfloor$
and check $\pi(Q)=m_n$, where $\pi$ counts primes. For the latter check
use a list containing all the distinct values $v=\lfloor Q/j\rfloor$
for $1\le j\le Q$.
Put $k=\lfloor\sqrt Q\rfloor$. List the quotients for $1\le j\le k$,
then the integers from $\lfloor Q/k\rfloor-1$ down to $1$.
The quotients in the first group decrease strictly, since
$Q/(j(j+1))>1$ for $j<k$. For $j>k$ we have $Q/j<k+1$,
so the quotient is at most $k\le\lfloor Q/k\rfloor$ and is in the list. The list is closed under division with
rounding down whenever the result is positive. For the first group use
$\lfloor\lfloor Q/j\rfloor/p\rfloor=\lfloor Q/(jp)\rfloor$,
and for the second use that all smaller positive integers are present.

Start with $C(v)=v-1$. For each integer $p$ from $2$ through
$\lfloor\sqrt Q\rfloor$ with $C(p)>C(p-1)$, visit the values $v\ge p^2$
in decreasing order and subtract
\[
 C(\lfloor v/p\rfloor)-C(p-1)\quad\text{from } C(v).
\]
At each step the surviving integers are the
primes already processed and integers with no smaller prime divisor.
Thus the test selects a prime $p$ and the subtraction removes the
products $pk$ with surviving $k\ge p$ exactly once. Decreasing order
uses the counts before this step. At the end $C(Q)=\pi(Q)$.

For logarithms write a positive integer as $2^k t$ with $1\le t<2$,
so its logarithm is $k\log 2+\log t$. For $1\le t\le2$ set
$z=(t-1)/(t+1)$. Then $0\le z\le1/3$ and
\[
 \log t=\log\frac{1+z}{1-z}=\int_0^z\frac{2}{1-u^2}\,du.
\]
Summing the first sixteen terms of the geometric series leaves the
integrand $2u^{32}/(1-u^2)$. Thus
\[
 0\le\log t-2\sum_{j=0}^{15}\frac{z^{2j+1}}{2j+1}
 =\int_0^z\frac{2u^{32}}{1-u^2}\,du
 \le\frac{2z^{33}}{33(1-z^2)}.
\]
Using $t=2$ also bounds $\log 2$. Denote the resulting lower and upper
bounds on $\log N$ by $\lambda(N)$ and $\rho(N)$. For $N>P$ put
\[
 d_-(N,P)=\lambda(N)-\rho(P),\qquad
 d_+(N,P)=\rho(N)-\lambda(P).
\]
For $3\le n\le12$ the lower bounds for both differences are positive,
so division gives
\[
 1-\frac{d_+(m_n,m_{n-1})}{d_-(q_n,q_{n-1})}
 \le w_n\le
 1-\frac{d_-(m_n,m_{n-1})}{d_+(q_n,q_{n-1})}.
\]
For example, at $n=3$ the two pairs are $(14,4)$ and $(43,7)$,
giving $0.30<w_3<0.32$. The accompanying \texttt{check.py} computes
all ten enclosures with rational arithmetic and verifies
$x_{12}>21.8$ and $\log 5>1.6$.

\subsection{Growth beyond the table}

For $x>0$ set $F(x)=1+1/x+2/x^2$, $U(x)=\log x-\log F(x)$ and
$\epsilon=0.36$. For $Q\ge q_{12}=2\,980\,878\,343$ put $x=\log Q$.
We use the bounds
\[
 \frac{Q}{x}F(x)\le\pi(Q)\le
 \frac{Q}{x}\left(F(x)+\frac{\epsilon}{x^2}\right).
\]
Indeed, Axler's lower bound \cite[Theorem~1.2, p.~1]{Ax} applies for
$Q\ge1\,332\,450\,001$ and gives the left inequality on dropping
positive terms. In his upper bound \cite[Theorem~1.1, (3), p.~1]{Ax},
valid for $Q>1$, the terms after $(Q/x)F(x)$ sum to $(Q/x^3)E(x)$, where
\[
 E(x)=\frac{6.35}{x}+\frac{24.35}{x^2}+\frac{121.75}{x^3}
       +\frac{730.5}{x^4}+\frac{6801.4}{x^5}.
\]
Each term decreases, so $E(x)\le E(21.8)<0.36$.

Take $Q=q_n$ at or above this threshold. Since $\pi(q_n)=m_n$,
multiplying by $x_n/q_n$ and dividing by $F(x_n)>0$ gives
\[
 1\le\frac{x_n m_n}{q_n F(x_n)}
 \le 1+\frac{\epsilon}{x_n^2 F(x_n)}.
\]
The logarithm of the middle expression is $U(x_n)-y_n$. Hence
\[
0\le U(x_n)-y_n\le
\log\left(1+\frac{\epsilon}{x_n^2 F(x_n)}\right)
\le\frac{\epsilon}{x_n^2 F(x_n)}.
\]
Here the last step uses $\log(1+t)\le t$ for $t\ge0$.
As $F(x_n)>1$, we obtain
\begin{equation}\label{band}
 U(x_n)-\frac{\epsilon}{x_n^2}\le y_n\le U(x_n).
\end{equation}
We use two calculus facts. First,
\[
 U'(x)=\frac1x+\frac{x+4}{x(x^2+x+2)}>\frac1x.
\]
Second, $U-\log$ is concave, since
$F F''-(F')^2=2/x^3+13/x^4+8/x^5+8/x^6>0$.
In particular $U$ is strictly concave.

The table gives $q_j>5q_{j-1}$ for $3\le j\le12$.
Assume this holds up to $n-1$ with $n\ge13$. In an optimal split
$i+j=n$ take $j\ge i$, so $7\le j<n$. Reducing $j$ by one gives
\[
 m_n=q_iq_j>5q_iq_{j-1}\ge5m_{n-1}.
\]
Thus $q_n>q_{n-1}\ge q_{12}$ and \eqref{band} applies at both ends.
Write $x=x_n$ and $\Delta$ for the change from $n-1$ to $n$.
Subtract the upper bound at $n-1$ from the lower bound at $n$ in
\eqref{band}. Since $1/t\ge1/x$ throughout $[x_{n-1},x]$, we get
\[
 \Delta y\ge \int_{x_{n-1}}^x U'(t)\,dt-\frac{\epsilon}{x^2}
 \ge\frac{\Delta x}{x}-\frac{\epsilon}{x^2}.
\]
Multiply by $x$ and substitute $\Delta x=\Delta\log m+\Delta y$,
which follows from $q_n=m_n r_n$. Moving $\Delta y$ to the left gives
\[
 (x-1)\Delta y\ge\Delta\log m-\frac{\epsilon}{x}
 >\log 5-\frac{0.36}{21.8}>0.
\]
Hence $r_n>r_{n-1}$ and
$q_n/q_{n-1}>5$, completing the induction without any assumption on
the shape of the minimiser.

\subsection{Strict decrease of the slopes}

Put $h=1.6$. All gaps $x_j-x_{j-1}$ for $j\ge3$ exceed $h$.
At $x=x_{12}$, the secant
slope of $U$ to the right is at most $U'(x)$ by concavity. Replacing
$U(x)$ by $y_{12}$ can raise this slope by at most
$\epsilon/(x^2(x_{13}-x))$ by \eqref{band}, while $y_{13}\le U(x_{13})$.
Since $U'$ decreases and $x>21.8$, we obtain
\[
 w_{13}\le U'(x)+\frac{\epsilon}{hx^2}
 \le U'(21.8)+\frac{\epsilon}{h(21.8)^2}<0.049<w_{12}.
\]
For $n\ge13$ put $x=x_n$. In $w_n-w_{n+1}$ the middle ordinate has
positive coefficient and the other two have negative coefficients.
Set $a=x-x_{n-1}$ and $b=x_{n+1}-x$. By \eqref{band},
\[
 w_n-w_{n+1}\ge
 \frac{U(x)-U(x-a)}{a}-\frac{U(x+b)-U(x)}{b}
 -\frac{\epsilon}{x^2}\left(\frac1a+\frac1b\right).
\]
The last term has magnitude at most $2\epsilon/(hx^2)$. Shortening both
secants of $U$ to length $h$ decreases the left slope and increases
the right slope by concavity. Since $U-\log$ is concave as well,
\[
 \begin{aligned}
 w_n-w_{n+1}
 &\ge \frac{2U(x)-U(x-h)-U(x+h)-2\epsilon/x^2}{h}\\
 &\ge \frac{-\log(1-h^2/x^2)-2\epsilon/x^2}{h}
 >\frac{h^2-2\epsilon}{hx^2}>0 .
 \end{aligned}
\]
This proves Lemma~\ref{num} and completes the proof of the theorem.

\paragraph{AI use by Haobo Ma and Wenlin Zhang.}
In preparing this manuscript, the authors used AI tools (ChatGPT Pro, Codex and Claude) for literature search, computation and checking. All proofs can be checked by hand, and the computations can be reproduced from the accompanying verification package. The authors take full responsibility for the content.

\end{document}